\documentclass[11pt,a4paper]{amsart}

\usepackage[margin=24mm]{geometry}
 \usepackage{amsmath,amssymb,amsthm}
\usepackage[hidelinks]{hyperref}

\theoremstyle{plain}
\newtheorem{theorem}{Theorem}[section]
\newtheorem{lemma}[theorem]{Lemma}

\newtheorem{theorema}{Theorem}

\theoremstyle{definition}

\newtheorem{remark}{Remark}[section]

\newcommand{\R}{\mathbb R}
\newcommand{\Q}{\mathbb Q}

\newcommand{\ip}[2]{\langle #1,#2\rangle}
\newcommand{\norm}[1]{\lVert #1\rVert}

\DeclareMathOperator{\Exp}{exp}
\DeclareMathOperator{\Sm}{sm}
\DeclareMathOperator{\Act}{Act_B}

\let\l\lambda
\let\Si\Sigma

\let\Om\Omega
\def\cP{\mathcal{P}}
\def\<{\langle}
\def\>{\rangle}

\numberwithin{equation}{section}
\allowdisplaybreaks[1]
\title{Finite-Dimensional Spaces where each Chebyshev set is convex}
\author{A.\,R.~Alimov, K.\,S.~Ryutin, I.\,G.~Tsar'kov}
\address{\textnormal{Lomonosov Moscow State University, Russia.}}
 \email{alexey.alimov@gmail.com, kriutin@yahoo.com, tsar@mech.math.msu.su}

\date{23 December 2026}
\begin{document}
\maketitle

\begin{abstract}
We solve the classical problem of characterizing the finite-dimensional normed space where every Chebyshev set is convex.
\end{abstract}

\section{Introduction}
Let $X$ be a finite-dimensional real normed space with norm $\|\,{\cdot}\,\|$ and closed unit ball
$  B=\{v\in X:\|v\|\le 1\}$.
The best approximation, that is, the distance of a given element~$x$ in a normed
linear space~$X$ from a~given nonempty set $M  \subset X$ is, by definition, $\rho(x,M):=\inf_{z\in M}\|x-z\| $.
For a given element~$x$ the set of all
nearest points (elements of best approximation or, briefly, best approximants) in~$M$
is denoted by~$P_M(x)$. In other words,
$$
 P_M(x):=\bigl\{y\in M : \|x-y\|=\rho(x,M)\bigr\}.
$$

A~nonempty set $M\subseteq X$ is called a~\emph{Chebyshev set} if
 every $x\in X$ has a unique point of best approximant in~$M$, that is, $P_M(x)$ is a~singleton.

The present paper gives an answer to the following classical question
of characterizing the finite-dimensional normed spaces where every Chebyshev set
is convex.

The problem of convexity of Chebyshev sets in concrete and abstract normed or asymmetric normed spaces
was extensively studied; here, we mention N.\,V.~Efimov and S.\,B.~Stechkin \cite{ES},
V.~Klee,
V.\,I.~Berdyshev, A.~Br\o ndsted,
L.\,P.~Vlasov, A.\,L.~Brown, V.\,S.~Balaganskii,
I.\,G.~Tsar'kov, and A.\,R.~Alimov. This list is far from being complete
(see, e.g., \cite{ATsBook22}, \cite{bv96}).

A~point $s$ of the unit sphere $S$ of a normed space~$X$ is a~\textit{smooth point}
if there is only one support hyperplane to~$S$ at~$s$;
a~point~$s$ is \textit{exposed\/} if there exists a~support hyperplane to~$S$ which meets~$S$
precisely at~$s$. The set of exposed of~$S$ is denoted by $\operatorname{exp} S$;
the set of smooth points of~$S$ is denoted by $\operatorname{sm} S$.
A~space~$X$ is called \textit{smooth\/} if $\operatorname{sm}S=S$.

Note that if a~finite-dimensional space $X$ is smooth, then each Chebyshev set in~$X$ is convex,
because in  a~finite-dimensional space each Chebyshev set is a~sun (see \cite[\S\,10.1]{ATsBook22}),
and each sun in a~smooth space  is convex \cite[\S\,6.1]{ATsBook22} (for suns, see \eqref{eq:sun} below).

Let us briefly recall the  results in the finite-dimensional setting.
The study of geometry of Chebyshev sets in finite-dimensional normed linear
spaces was initiated by L.\,N.\,H.~Bunt, H.~Mann, T.~Motzkin in the 1930th (see, e.g., \cite[\S\,6.2]{ATsBook22}).
Bunt (1934) was the first to show that in~$\mathbb R^n$ the classes of Chebyshev sets and
convex closed sets coincide. Later, Motzkin  showed that on the normed plane each Chebyshev set
is convex if and only if the space is smooth.
Kritikos in 1938, independently of Bunt proved the convexity of Chebyshev sets in~$\mathbb R^n$.
Efimov and Stechkin \cite{ES} were the first to publish a correct
proof of the convexity of a~compact Chebyshev set in a Hilbert space  and posed the problem of
characterization of spaces where each \textit{bounded} Chebyshev set is convex. A~complete
answer to this problem was given by Tsar'kov \cite{Tsa84}.

\begin{theorema}[\rm L.\,N.\,H.~Bunt, H.~Mann, T.~Motzkin]\label{th-Bunt}
A~Chebyshev set
on a~normed plane~$X$ is convex if and only if~$X$ is smooth.
\end{theorema}

\begin{remark}\label{rem-nonconvChM}
If the unit sphere of~$X$ contains a~nonsmooth exposed point~$s$, then
one can easily construct a~nonconvex Chebyshev set~$M$ in~$X$, \textit{viz.},
$
 M = \bigl\{x\in X\mid \max \{f_1(x), f_2(x)\}\ge 1\bigr\}$,
where $f_1, f_2\in S^*$, $f_1\ne f_2$, are support functionals to~$B$ at~$s$ such that $f_i(s)=1$, $i=1,2$.

In a two-dimensional space, each nonsmooth point of the unit sphere is an exposed point.
\end{remark}

Br\o ndsted \cite{Brondsted}
characterized the three-dimensional asymmetric normed space
where each Che\-by\-shev set is convex. The same  characterization at the same time was
obtained by
Berdyshev~\cite{Berdyshev}. Brown \cite{Brown} characterized the four-dimensional normed linear spaces
where each Chebyshev set is convex; Brown's characterization was later extended to the asymmetric
case by A.\,R.~Alimov.

The results of Berdyshev, Br\o ndsted, and Brown can be formulated as follows.
\smallskip

\begin{theorema} [\rm V.\,I.~Berdyshev, A.~Br\o ndsted, and A.\,L.~Brown]\label{t-B}
Let $X$ be a normed space of dimension  $3$ or~$4$.
Then each Chebyshev set in~$X$ is convex if and only if each
exposed point unit ball of~$X$ is a~smooth point, i.e.,
\begin{equation}\label{main_cond}
\Exp B\subseteq\Sm B.
\end{equation}
\end{theorema}

Spaces with property \eqref{main_cond} are sometimes called BBB-spaces (Berdyshev--Br\o ndsted--Brown spaces).

Brown \cite{Brown} conjectured that  this characterization also holds for all $n$-dimensional spaces
(below, this conjecture is called the Berdyshev--Br\o ndsted--Brown problem).

The main result solves this conjecture in affirmative.

\begin{theorem}\label{th:main}
Let $X$ be a finite-dimensional real normed space. If every exposed point of its unit ball is smooth,
then every Chebyshev set in~$X$ is convex.
\end{theorem}

The proof (see \S\,\ref{sec:separation})
compares approximative properties of a set in the given norm of $X$ and in an auxiliary Euclidean norm. The main step is to show that the points $y\notin M$ with a unique Euclidean nearest point $p\in M$ such that $v\mapsto\ip{y-p}{v}$ exposes a single point in $B$ form a dense set. To this end we compare distances to the Minkowski sums $M+tA$ and $M+tB$, where $A\subseteq B$. We then use the sun property and our assumption on the space to separate every point outside of $M$ by a closed half-space containing $M$.

An important role in the proof is played by properties of the level surfaces of the distance function $\rho(\cdot,M)$
and of $t$-neighborhoods of~$M$ with respect to various balls.
This is turn is related to the study of
the eikonal equation via the machinery of geometric approximation theory;
in particular,  each successive front is the boundary of the neighborhood of the preceding front (at least, locally),
and so the above two-ball setting resembles that inherent for birefringence.
In fact, here the duality between the Huygens principle and geometric approximation theory
(in the original and dual spaces) is manifested.
A~similar problem of description of smooth solutions of the eikonal equation is discussed in~\S\,\ref{s-eiq}.
We hope that the methods of the proof of Theorem~1.1 can be used in the study of the solutions of the eikonal equation
in nonsmooth norms.

\section{Notation and preliminaries}\label{sec:prelim}
We identify $X$ with $\R^n$,  $n\ge1,$ we fix
an auxiliary Euclidean inner product $\ip{\cdot}{\cdot}$ and let $|\cdot|$ be the corresponding norm. All topological notions may be defined using this norm, since it is equivalent to the original norm $\|\,{\cdot}\,\|$. For a nonempty closed set $S\subseteq X$, we define  the distance function and the metric projection in the Euclidean metric by
\[
 \rho_2(x,S)=\min_{p\in S}|x-p|,\qquad
 \Pi_S(x)=\{p\in S:|x-p|=\rho_2(x,S)\}.
\]
Let
\[
 R:=\max_{b\in B}|b|>0,\qquad
 U(c,r):=\{x:|x-c|<r\}\quad(r>0).
\]
We write $\overline{U(c,r)}$ for the closed ball. The constant $R$ depends only on the original norm and the choice of Euclidean structure; in particular, $|a|\le R$ for $a\in A\subseteq B$.

 The symbol $\Pi_S$ always refers to the auxiliary Euclidean metric, while $P_M$ denotes the single-valued projection onto a Chebyshev set in the original norm. In particular, even if $M$ is a~Chebyshev set, the set $\Pi_M(x)$ need not be a singleton.

For a nonempty compact convex set $A$, let $h_A$ denote its support function and let $F_A(f)$ be the face exposed by a nonzero linear functional $f$. As usual we identify a functional with some vector   and write $f(w)=\ip{f}{w},w\in V$. We recall
$
 h_A(f)=\max_{a\in A}\ip{f}{a},\,
 F_A(f)=\{a\in A:\ip{f}{a}=h_A(f)\}.$
We consider the faces $F_A(f)$ only for $f\ne0$. In particular, $F_B(f)=\{v\}$ means that $v$ is an exposed point of $B$. If $A\subseteq B$, then $h_A(f)\le h_B(f)$ and
\[
 h_A(f)=h_B(f)\quad\Longleftrightarrow\quad A\cap F_B(f)\ne\varnothing.
\]
The support function of a compact set $A$ is continuous, since $
 |h_A(f)-h_A(g)|\le \bigl(\max_{a\in A}|a|\bigr)|f-g|.$

 Any Chebyshev set $M$ is closed. For any nonempty closed set $S$ we have $P_S,\Pi_S\not=\varnothing$.
 The functions $\rho_2(\cdot,S)$ and $\rho(\cdot,S)$ are 1-Lipschitz in their respective norms.
If $x_j\to x$ and $p_j\in\Pi_S(x_j)$, then $(p_j)$ is bounded. If $p_j\to p$ along a subsequence, then $p\in\Pi_S(x)$.

The next result is trivial (see, e.g., \cite{v73}).
\begin{lemma}\label{lem:segment}
Let $S\subseteq X$ be nonempty and closed, $x\notin S$, and $p\in\Pi_S(x)$. Then for every $\lambda\in(0,1)$ the point $y=p+\lambda(x-p)$ satisfies $\Pi_S(y)=\{p\}$.
\end{lemma}

Thus if  the point  $x$ belongs to an open set $V\subseteq X\setminus S$, then $y=p+\lambda(x-p)$ also belongs to $V$ for $\lambda<1$ sufficiently close to $1$. Moreover, $y-p$ and $x-p$ are collinear. In particular, the points with a unique Euclidean projection are dense in $X\setminus S$. It will be crucial below that we can also  preserve the direction of the normal.

For a compact set $A$ and $t\ge0$, we use the Minkowski sum
$
 M+tA=\{p+ta:p\in M,\ a\in A\}.
$
If $M$ is nonempty and closed and $A$ is nonempty and compact, then $M+tA$ is nonempty and closed for every $t\ge0$; moreover the euclidean nearest point in $M+tA$ exists and can be represented as $p+ta$, with $p\in M$ and $a\in A$ (the representation need not be unique).

We have $M+tB=\{z:\exists p\in M,\ \norm{z-p}\le t\}$. Since the distance to $M$ is attained,
\begin{equation}\label{eq:level}
 M+tB=\{z:d(z,M)\le t\},\qquad
 z\in\partial(M+tB),\ t>0\ \Longrightarrow\ \rho(z,M)=t.
\end{equation}
Indeed, $M+tB$ is closed, so its boundary points belong to it and satisfy $\rho(z,M)\le t$. By continuity of the distance function, the strict inequality $\rho(z,M)<t$ would imply that $z$ is an interior point. If $x\notin K$, where $K$ is nonempty and closed, then every point $z\in\Pi_K(x)$ lies on the boundary of~$K$.

\begin{lemma}\label{lem:pair}
Let $M\subseteq X$ be nonempty and closed and let $A\subseteq X$ be nonempty compact and convex.
Let $s>0$ and $y\notin M+sA$. Let $z\in\Pi_{M+sA}(y),$  $z=p+sa$ with $p\in M$, $a\in A$. Then $u=y-z$ is nonzero and
\begin{equation}\label{eq:pair}
 p\in\Pi_M(y-sa),\qquad a\in F_A(u).
\end{equation}
\end{lemma}
\begin{proof}
For every $q\in M$, the point $q+sa$ belongs to $M+sA$. Hence
\[
 |(y-sa)-p|=|y-z|\le |y-(q+sa)|=|(y-sa)-q|,
\]
which proves the first inclusion. For the second, we fix any $a'\in A$. For $0<\theta<1$, the point $p+s(a+\theta(a'-a))$ belongs to $M+sA$, so
\[
 |u|^2\le |u-s\theta(a'-a)|^2.
\]
Expanding the square we arrive at
\[
 \ip{u}{a'-a}\le\frac{s\theta}{2}|a'-a|^2.
\]
Making $\theta\to 0$, we find that  $\ip{u}{a'-a}\le0$ for every $a'\in A$, which means that $a\in F_A(u)$.
\end{proof}

We recall that  the projection $P_M$ onto a Chebyshev set in a~finite-dimensional space is continuous
(see, e.g.,  \cite[Theorem 5.10]{ATsBook22})
and if $P_M(x)=p$, then
\begin{equation}\label{eq:sun}
 P_M(p+\lambda(x-p))=p\qquad(\lambda>0)
\end{equation}
(the solarity); i.e., each Chebyshev set in a~finite-dimensional space  is a sun
(see, e.g., \cite[Theorem 7.18]{ATsBook22}).

\section{A comparison lemma for parallel sets}\label{sec:comparison}
Let $A\subseteq B$. It is clear that  $\rho_2(x,M+tA)\ge \rho_2(x,M+tB)$ for $t\ge0$. To prove the reverse inequality on an open region, the following local condition on the support functions suffices.

\begin{lemma}[Main lemma]\label{lem:comparison}
Let $M\subseteq X$ be nonempty and closed, $B$ the unit ball of the original norm, $A\subseteq B$ a nonempty compact convex set, and
$
 R=\max_{b\in B}|b|,\, V=U(c,r)\subseteq X\setminus M, r>0.
$

Suppose that for \emph{every} $y\in V$ and \emph{every}  $p\in\Pi_M(y)$,
\begin{equation}\label{eq:support-hyp}
 h_A(y-p)=h_B(y-p).
\end{equation}
Then for every $x\in U(c,r/2)$ and every $t$ satisfying $0<t<r/(2R)$, we have
\begin{equation}\label{eq:comparison}
 \rho_2(x,M+tA)=\rho_2(x,M+tB).
\end{equation}
\end{lemma}

The vector $y-p\not=0$ since $V\cap M=\varnothing$. Condition~\eqref{eq:support-hyp} means precisely that $A$ meets every face $F_B(y-p)$ corresponding to the points $y,p$ above. We do not assume that $M$ is a~Chebyshev set or that $B$ is smooth. The proof uses only compactness and convexity of $B$, not its symmetry.

\begin{proof}
We fix  admissible $x,t$ and an arbitrary  $b\in B$. For $s\in[0,t]$, put
$
 y_s=x-(t-s)b, g(s)=\rho_2(y_s,M+sA).
$
Then $y_0=x-tb$ and $y_t=x$, so
$
 g(0)=\rho_2(x-tb,M), g(t)=\rho_2(x,M+tA).
$
We shall prove that $g(t)\le g(0)$.

For a fixed $s\in(0,t]$, we choose $z_s\in\Pi_{M+sA}(y_s),$  $z_s=p_s+sa_s$, where $p_s\in M$, $a_s\in A$. Put
$
 w_s=y_s-sa_s,  u_s=w_s-p_s=y_s-z_s.
$
We have:
\[
 \begin{aligned}
 |w_s-c|&\le |x-c|+(t-s)|b|+s|a_s|\\
 &\le |x-c|+tR<r/2+r/2=r.
 \end{aligned}
\]
Hence $w_s\in V$ and, in particular, $w_s\notin M$. It follows that $u_s\ne0$. Consequently, $y_s\notin M+sA$, since otherwise its nearest point $z_s$ would equal $y_s$. Applying Lemma~\ref{lem:pair}, we obtain $p_s\in\Pi_M(w_s)$ and $a_s\in F_A(u_s)$.

For $s=0$, we have $y_0\in V$, since $|y_0-c|\le |x-c|+tR<r$. First choose $p_0\in\Pi_M(y_0)$ and then $a_0\in F_A(y_0-p_0)$. Put $z_0=p_0$, $w_0=y_0$, and $u_0=y_0-p_0$. The existence of $a_0$ follows from compactness of $A$; it does not affect the choice of the nearest point $z_0$.

Thus for each $s\in[0,t]$ we have chosen points satisfying
\[
 w_s\in V,\quad p_s\in\Pi_M(w_s),\quad
 u_s=w_s-p_s\ne0,\quad a_s\in F_A(u_s),\quad |u_s|=g(s).
\]
Since hypothesis~\eqref{eq:support-hyp} applies to \emph{any} nearest point to $w_s$, it applies to our chosen pair $w_s,p_s$. Therefore $h_A(u_s)=h_B(u_s)$. As $b\in B$ and $a_s\in F_A(u_s)$,
\begin{equation}\label{eq:linear-sign}
 \ip{u_s}{b-a_s}
 =\ip{u_s}{b}-h_A(u_s)\le h_B(u_s)-h_A(u_s)=0.
\end{equation}

Let $s\in[0,t)$ and $0<h\le t-s$. The point $p_s+(s+h)a_s\in M+(s+h)A$ and we can estimate  $g(s+h)$. Since $y_{s+h}=y_s+hb$, we obtain
\begin{align}
 g(s+h)^2&\le |y_s+hb-p_s-(s+h)a_s|^2\notag\\
 &=|u_s+h(b-a_s)|^2\notag\\
 &=g(s)^2+2h\ip{u_s}{b-a_s}+h^2|b-a_s|^2\notag\\
 &\le g(s)^2+4R^2h^2.\label{eq:step}
\end{align}
The last line uses \eqref{eq:linear-sign} and the estimate $|b-a_s|\le |b|+|a_s|\le 2R$. Note that at each step a single suitable minimizing pair at the current value of $s$ suffices; neither uniqueness nor continuity of this choice in $s$ is required.

For any integer $N\ge1$, let $h=t/N$ and apply \eqref{eq:step} at $s=0,h,\ldots,(N-1)h$. Summing the $N$ inequalities gives
\[
 g(t)^2-g(0)^2\le 4R^2Nh^2=\frac{4R^2t^2}{N}.
\]
The quantities $g(t)$ and $g(0)$ do not depend on $N$. We conclude that $g(t)\le g(0)$.

We have therefore proved for every $b\in B$ that
\[
 \rho_2(x,M+tA)\le \rho_2(x-tb,M).
\]
By the definition of the Minkowski sum,
\[
 \min_{b\in B}\rho_2(x-tb,M)=\min_{p\in M,\, b\in B}|x-p-tb|=\rho_2(x,M+tB).
\]
The first minimum exists by compactness of $B$ and continuity of $\rho_2$; the second exists since $M+tB$ is closed. Hence $\rho_2(x,M+tA)\le \rho_2(x,M+tB)$. The reverse inequality follows from the inclusion $M+tA\subseteq M+tB$.
\end{proof}

{\bf Remark on the proof.} Since the support functions agree, the term linear in $h$ in \eqref{eq:step} is nonpositive. The sum of the quadratic errors over $N$ steps tends to zero. This permits us to obtain an exact equality of distances~\eqref{eq:comparison}.

\section{Density of points with singleton exposed faces}\label{sec:density}
\begin{theorem}\label{th:density}
Let $M\subseteq X$ be a Chebyshev set, $\dim X<\infty,$ $B$ is the unit ball of $X$. Then the set
\begin{equation}\label{eq:good-set}
 \mathcal G=\{x\in X\setminus M:\ \exists p\in M:\ \Pi_M(x)=\{p\},\ F_B(x-p)\text{ is a singleton}\}
\end{equation}
is dense in $X\setminus M$. In other words, every nonempty open subset of $X\setminus M$ contains a point of $\mathcal G$.
\end{theorem}

We remark that no additional assumptions (such as  \eqref{main_cond}) on the space are needed.
\begin{proof}
Suppose that $\mathcal G$ is not dense in $X\setminus M$. Since $M$ is closed, there exists a nonempty open set $U\subseteq X\setminus M$ such that $U\cap\mathcal G=\varnothing$.

1. For every $x\in U$ and every $p\in\Pi_M(x)$, the face $F_B(x-p)$ contains at least two points. Indeed, if $F_B(x-p)$ were a singleton for some pair $x,p$, then for $\lambda\in(0,1)$ sufficiently close to $1$, the point $y=p+\lambda(x-p)$ would lie in $U$. By Lemma~\ref{lem:segment}, $\Pi_M(y)=\{p\}$, and $y-p=\lambda(x-p)$ implies $F_B(y-p)=F_B(x-p)$. Hence $y\in\mathcal G$, contrary to the choice of $U$.

Consider the countable family of nonempty compact convex sets
\[
 A=B\cap\overline{U(a,\delta)},\qquad a\in\Q^n,\quad \delta\in\Q,\quad \delta>0.
\]
 Any two distinct points $v,w\in B$ lie in two disjoint sets of this family: simply take two disjoint closed Euclidean balls with rational centers and radii containing $v$ and $w$, respectively. Consider all pairs $(A_1,A_2)$ in this family such that $A_1\cap A_2=\varnothing$. There are at most countably many such pairs. For each pair, set
\[
 E(A_1,A_2)=\left\{x\in U:\ \begin{array}{l}
 \text{there exists }p\in\Pi_M(x)\text{ such that}\\
 h_{A_1}(x-p)=h_{A_2}(x-p)=h_B(x-p)
 \end{array}\right\}.
\]
The sets $E(A_1,A_2)$ cover $U$. Indeed, given $x\in U$, we choose $p\in\Pi_M(x)$ and two distinct points $v,w\in F_B(x-p)$. Place them in disjoint sets $A_1,A_2$ of the above form, respectively. Then each $A_i$ meets the face $F_B(x-p)$; since $A_i\subseteq B$, the required support function equalities follow.

Each $E(A_1,A_2)$ is relatively closed in $U$. To see this, let $x_j\in E(A_1,A_2)$ and $x_j\to x\in U$. For each $j$, we choose $p_j\in\Pi_M(x_j)$ satisfying both equalities in the definition of $E(A_1,A_2)$. There is a subsequence of $(p_j)$ converging to some $p\in\Pi_M(x)$. By continuity of the support functions, along this subsequence we have, for $i=1,2$,
\[
 h_{A_i}(x-p)=\lim_j h_{A_i}(x_j-p_j)=\lim_j h_B(x_j-p_j)=h_B(x-p).
\]
Thus $x\in E(A_1,A_2)$.

The open subset $U$ of Euclidean space is a Baire space. Since it is covered by the countable family of relatively closed sets $E(A_1,A_2)$, at least one of them has nonempty interior relative to $U$. We fix  the corresponding disjoint sets $A_1,A_2$ and a nonempty open ball $V=U(c,r)\subseteq E(A_1,A_2)\subseteq U$.

2.
 We claim that
\begin{equation}\label{eq:all-projections}
 h_{A_i}(y-p)=h_B(y-p)\qquad(y\in V,\ p\in\Pi_M(y),\ i=1,2).
\end{equation}
We fix arbitrary $y\in V$ and $p\in\Pi_M(y)$. Choose $\lambda\in(0,1)$ sufficiently close to $1$ that $y'=p+\lambda(y-p)$ also lies in $V$. By Lemma~\ref{lem:segment}, $\Pi_M(y')=\{p\}$. Since $y'\in E(A_1,A_2)$, the point $p$ must satisfy the equalities in the definition of $E(A_1,A_2)$. Hence $h_{A_i}(y'-p)=h_B(y'-p)$ for $i=1,2$. Substituting $y'-p=\lambda(y-p)$  we obtain \eqref{eq:all-projections}.

3.
Recall that $R=\max_{b\in B}|b|$. We fix  $t\in(0,r/(2R))$ and write $K=M+tB$ and $V_0=U(c,r/2)$. Condition~\eqref{eq:all-projections} allows us to apply Lemma~\ref{lem:comparison}  to the pairs $(A_1,B)$ and $(A_2,B)$, with the same $V,t$. We obtain
\begin{equation}\label{eq:triple}
 \rho_2(x,M+tA_1)=\rho_2(x,M+tA_2)=\rho_2(x,K)\qquad(x\in V_0).
\end{equation}
Moreover, $V_0\cap K=\varnothing$: if $x=p+tb\in V_0$ with $p\in M$, $b\in B$, then $|p-c|\le |x-c|+tR<r$, contrary to $V\cap M=\varnothing$.

4.
The set $K$ is closed, while $V_0$ is open and disjoint from $K$. Thus, by Lemma~\ref{lem:segment}, there is a point $x\in V_0$ with a unique Euclidean nearest point $z\in K$. For each $i=1,2$, take $z_i\in\Pi_{M+tA_i}(x)$; these points exist because both sets $M+tA_i$ are nonempty and closed. We have $z_i\in K$ and, by \eqref{eq:triple},
\[
 |x-z_i|=\rho_2(x,M+tA_i)=\rho_2(x,K)=|x-z|.
\]
The uniqueness of the Euclidean nearest point in $K$ gives $z_1=z_2=z$. In particular, $z\in(M+tA_1)\cap(M+tA_2)$, so
\[
 z=p_1+ta_1=p_2+ta_2,\qquad p_i\in M,\quad a_i\in A_i.
\]
Since $A_1\cap A_2=\varnothing$, the points $a_1,a_2$ are distinct. By $p_1-p_2=t(a_2-a_1)$ and $t>0$, we have $p_1\ne p_2$. Furthermore, $z\in\partial K$, since $x\notin K$ and $z$ is a Euclidean nearest point in $K$. By \eqref{eq:level}, $\rho(z,M)=t$. At the same time, for $i=1,2$,
\[
 t=\rho(z,M)\le\norm{z-p_i}=t\norm{a_i}\le t,
\]
where the last inequality follows from $a_i\in B$. Thus $p_1$ and $p_2$ are two distinct nearest points to $z$ in the original norm. This contradicts the Chebyshev property of $M$.
\end{proof}

\section{The proof of Theorem~\ref{th:main}}\label{sec:separation}

\begin{lemma}\label{lem:realization}
Let $M\subseteq X$ be a Chebyshev set, $x\notin M$, and $p\in\Pi_M(x)$ any Euclidean nearest point. Then there exists a point $v\in F_B(x-p)$ such that
\begin{equation}\label{eq:realized-ray}
 P_M(p+sv)=p\qquad(s>0).
\end{equation}
\end{lemma}
\begin{proof}
If $\Pi_M(x)$ is not a singleton, replace $x$ by $x'=p+\lambda(x-p)$ for any $0<\lambda<1$. By Lemma~\ref{lem:segment}, $\Pi_M(x')=\{p\}$, and $F_B(x'-p)=F_B(x-p)$. Hence it suffices to prove the assertion when $\Pi_M(x)=\{p\}$.

Let $R=\max_{b\in B}|b|$. Choose a sequence of positive numbers $t_j\downarrow0$ with $t_jR<\rho_2(x,M)$ for all $j$, and set $K_j=M+t_jB$. Then $x\notin K_j$: otherwise $x=q+t_jb$ with $q\in M$, $b\in B$, and hence $\rho_2(x,M)\le |x-q|\le t_jR$, a contradiction. Take
\[
 z_j=p_j+t_jv_j\in\Pi_{K_j}(x),\qquad p_j\in M,\quad v_j\in B.
\]
By Lemma~\ref{lem:pair}, $v_j\in F_B(x-z_j)$. Since $M\subset K_j$, we have
\[
 \rho_2(x,M)\le |x-p_j|\le |x-z_j|+t_jR\le \rho_2(x,M)+t_jR.
\]
Consequently, $(p_j)$ is bounded and $|x-p_j|\to \rho_2(x,M)$. Every convergent subsequence of $(p_j)$ has its limit in $\Pi_M(x)=\{p\}$, so the entire sequence satisfies $p_j\to p$. Also, $|z_j-p_j|=t_j|v_j|\le t_jR\to0$, and hence $z_j\to p$. By compactness of $B$, we may pass to a subsequence $v_j\to v\in B$ (retaining the same indices). Taking limits in the equalities $\ip{x-z_j}{v_j}=h_B(x-z_j)$ gives $v\in F_B(x-p)$.

On the other hand, $z_j\in\partial K_j$: a Euclidean nearest point to $x\notin K_j$ cannot lie in the interior of $K_j$. By \eqref{eq:level}, we have $\rho(z_j,M)=t_j$. The inequalities
\[
 t_j=\rho(z_j,M)\le\norm{z_j-p_j}=t_j\norm{v_j}\le t_j
\]
show that $p_j=P_M(z_j)$ and $\norm{v_j}=1$. Since $z_j=p_j+t_jv_j$, solarity \eqref{eq:sun} with $\lambda=s/t_j$ yields $P_M(p_j+sv_j)=p_j$ for every $s>0$.

Now fix any $s>0$. By continuity of $P_M$, using the subsequence already chosen with $v_j\to v$ and the convergence $p_j\to p$, we obtain $P_M(p+sv)=p$. The limit point $v$ is independent of $s$: the same subsequence works for every fixed $s$. This proves \eqref{eq:realized-ray}.
\end{proof}

We need the following easy fact.
Let $f\ne0$ and let $v\in F_B(f)$ be a smooth point of the unit ball $B$. Then, for every $w\in X$,
$
 \lim_{\tau\downarrow0}\frac{\norm{v+\tau w}-1}{\tau}
 =\frac{\ip{f}{w}}{h_B(f)}.
$

\begin{lemma}\label{lem:support}
Let $M$ be a Chebyshev set, $p\in M$, $f\in X\setminus\{0\}$, and $v\in F_B(f)$. Suppose that $v$ is a smooth point of $B$ and that $P_M(p+sv)=p$ for all $s>0$. Then
\begin{equation}\label{eq:global-support}
 \ip{f}{q-p}\le0\qquad(q\in M).
\end{equation}
\end{lemma}
\begin{proof}
Since $f\ne0$ and $0\in\operatorname{int}B$, we have $h_B(f)>0$ and $\norm{v}=1$. We fix an arbitrary  $q\in M$. The assumption $P_M(p+sv)=p$ for $s>0$ gives
\[
 s=\norm{p+sv-p}\le\norm{p+sv-q}.
\]
Dividing by $s>0$ and putting $\tau=1/s$, we obtain
\[
 \norm{v-\tau(q-p)}\ge1\qquad(\tau>0).
\]
Since $v$ is smooth, the one-sided directional derivative of the norm at $v$ in direction $w$ equals $\ip{f}{w}/h_B(f)$. Applying this with $w=p-q$, we have
\[
 0\le \lim_{\tau\downarrow0}\frac{\norm{v+\tau(p-q)}-1}{\tau}
 =\frac{\ip{f}{p-q}}{h_B(f)}.
\]
Since $h_B(f)>0$ and $q$ is arbitrary, this proves \eqref{eq:global-support}.
\end{proof}

\begin{proof}[Proof of Theorem~\ref{th:main}]
Let $M$ be a~Chebyshev set and suppose $\Exp B\subseteq\Sm B$. If $M=X$, there is nothing to prove. We fix
an arbitrary  $x\notin M$ and define  $d_0=\rho_2(x,M)>0$. The ball $U(x,d_0/3)$ is contained in $X\setminus M$. By Theorem~\ref{th:density}, there is a point $y\in\mathcal G\cap U(x,d_0/3)$. Let $p$ be the unique Euclidean nearest point to $y$, put $f=y-p$, and denote the (unique) element of the face $F_B(f)$ by $v$. Lemma~\ref{lem:realization} ensures the existence of a point in this face satisfying \eqref{eq:realized-ray}; since the face is a singleton, that point is $v$. By  condition \eqref{main_cond}, the exposed point $v$ is smooth. Lemma~\ref{lem:support} now gives a closed half-space $H=\{q:\ip{f}{q-p}\le0\}$ containing $M$.

On the other hand, by the Lipschitz continuity of $\rho_2(\cdot,M)$ and our choice of $y$, we have $|f|=\rho_2(y,M)\ge d_0-|x-y|>|x-y|$. Hence the Cauchy--Schwarz inequality gives
\[
 \ip{f}{x-p}=|f|^2+\ip{f}{x-y}\ge |f|(|f|-|x-y|)>0.
\]
Consequently, $x\notin H$. Thus, for each point $x\notin M$, we have constructed a closed half-space $H_x$ containing $M$ but not $x$. It follows that
\[
 M=\bigcap_{x\in X\setminus M}H_x.
\]
Therefore $M$ is convex.
\end{proof}

\begin{remark}
The conclusion of Theorem~\ref{th:density} can be strengthened
to the effect that the set $\mathcal G$ is a dense $G_\delta$ subset of $X\setminus M$.
The above argument can be also applied to finite-dimensional asymmetric normed spaces.
\end{remark}

Another possible generalization of this approach is as follows.
The set of acting points of the unit sphere for a Chebyshev set $M$ is defined by
$
 \Act(M)=\left\{\frac{x-P_M(x)}{\rho(x,M)}:x\in X\setminus M\right\}\subset\partial B$
 (see \cite{Alimov}, \cite{AI}).
For a symmetric norm this agrees, up to reflection, with the opposite sign convention used in the literature; exposedness and smoothness are invariant under reflection. Thus, we have
$$
\textit{If $M$ is a~Chebyshev set and $\Exp B\cap\Act(M)\subseteq\Sm B$, then $M$ is convex}.
$$

\section{Some remarks on BBB-spaces
and smooth solutions of the eikonal equation}\label{s-eiq}

One of interesting challenges in geometric approximation theory involving
the concept of (various) suns is related to the Hamilton--Jacobi equations. We will
illustrate this by considering the simple example of the \textit{eikonal equation}, which is
the fundamental equation of geometrical optics:
\begin{equation}
\label{eq1.1}
|\nabla f(x)|=n,
\end{equation}
where $n=n(x)$
is the refractive index, and $|\cdot|$ is the standard Euclidean norm on~$\mathbb R^n$.
Geometrical optics is a branch of optics in which it is assumed that the wavelength
is negligibly small, and the eikonal equation is derived from the wave equation for
a complex amplitude (the Helmholtz equation). The function $f$ is called an eikonal.
The surfaces $f=\operatorname{const}$  are called geometrical wave surfaces or geometrical wave
fronts. The eikonal equation can also be regarded as the Hamilton--Jacobi equation
for the variational problem
$\delta\int n\,ds=0$,
the optical counterpart of which goes back to Fermat's principle, also known as the
principle of the shortest optical path.

One of the promising directions of geometric approximation theory deals
with the solutions of the Hamilton--Jacobi equations, including, in particular, the the
eikonal equation $ \|\nabla u\|_{X^*}=1$, where $u = u(x)$  is a function defined on a~subset
of~$X$. This equation is a~natural generalization of the classical eikonal equation \eqref{eq1.1},
where the
function $u = u(x) $ (a solution of this equation) is usually defined on an open subset of~$\mathbb R^n$.

As background references for geometrical optics we refer to
Arnol'd \cite{28}, Born and Wolf \cite{48}, Bruce and Giblin \cite{77},
Kravtsov and Orlov [149], Arnol'd \cite{149}, and Poston and Stewart [180]; for some advances
on the eikonal equation, see
Kruzhkov \cite{Kruzhkov},
Caffarelli and Crandall~\cite{cf10}, Subbotin \cite{Subb}, Tsar'kov \cite{Tsa17}, \cite{Tsa23}, \cite{Tsa20},
Nikolov and Thomas \cite{Nikolov}, Kolasi\'nski and Santilli \cite{KS}.

Here, we note that the smoothness of a solution of the eikonal equation
is related to the geometric-approximation notion of the local solarity of the level surfaces of this
solution. For this reason, one considers the local solarity (regularity) properties
and singular points of hypersurfaces. We note that in approximation theory there are
various definitions of suns, out of touch with geometric optics. For the first time,
the concept of a~sun was coined by
N.\,V.~Efimov and S.\,B.~Stech\-kin \cite{ES}, who noticed that, from each point of a~compact  Chebyshev set
there emanates a~``solar'' ray such that the starting point of this ray is a~nearest
to each point of this ray.
In what follows, it had become clear that this solarity property is a geometric
reformulation of Kolmogorov's criterion (a characterization of a~best approximant).
In an incomprehensible mysterious way, the names ``sun'' and ``rays''
turned out to be related to basic
notions of geometric optics, such as emitting surface, wave front, and light ray.

The eikonal equation describes the propagation of light rays in a homogeneous isotropic medium
(in a~geometrical optics approximation). For a concise
statement of this problem, with indication of a~number of simple domains for which
the eikonal equation  has a~solution, the reader may consult Hiriart-Urruty
\cite[Problem~8]{121}.

Specialists working in the field of geometric optics have known for a very long time that
in~ $\mathbb R^n$ each smooth solution of the eikonal equation is an affine functional $x^*(x)+C$,
where $x^*$ is a~norm-one linear continuous functional.

The next theorem shows in particular that
if a~BBB-space (see \eqref{main_cond}) is nonsmooth,
then the class of nonsmooth solution of the classical eikonal equation is much wider.

\begin{theorem}
Let $X$ be a finite-dimensional normed linear space.
Then the set of all  $C^1$-solution of the eikonal equation
$\|\nabla u(x) \|_{X^*} =1$ consists precisely of the functions $u(x) =\<x^*, x\>+C$, where
$\|x^*\|_{X^*} =1$
if and only if $X$ is a~smooth space.
\end{theorem}

\begin{remark}
In what follows, a $C^1$-smooth solution will be simply referred to as a smooth solution.
\end{remark}

\begin{proof}
We first note that the affine functions $\<x^*, x\>+C$ are
smooth solutions of the eikonal equation  in each space.

Let $X$ be a nonsmooth space.
Then the unit sphere~$S$ contains a~nonsmooth point~$x_0$.
Correspondingly, there exist two different support functionals $f_0, f_1\in S^*$
to the sphere at the point~$x_0$.
We set: $\Gamma_i:=f_i^{-1}(1)$, $i=0,1$. Let $\pi:=\Gamma_0\cap \Gamma _1$ and $L\subset X$
be the two-dimensional
space in~$X$ such that  $(\pi -x_0)\oplus L = X$.
It is clear that  $x_0$ is a~nonsmooth point of the unit sphere  $S_L:=S\cap L$ of the space~$L$.
Hence we can assume without loss of generality that each of the straight lines
$\Gamma^i_L =\Gamma_i\cap L$, $i=0, 1$,
is a~Chebyshev set in~$L$.
One can easily construct a~$C^1$-smooth strictly convex curve~$\gamma$ in~$L$
which splits the space~$L$ into two unbounded connected components $\Om _+$, $\Om _-$ (the component
$\Om _+$ is strictly convex) and such that
each tangent line at each point~$x$ is the intersection of the level surface
$G_{\l }=f^{-1}_{\l }(x)$
of the norm-one function
$f^*_{\l  } :=\l f_0 +(1-\l ) f_1$, $\l \in [0,1]$,  with the space~$L$.
The curve~$\gamma$ is a~Chebyshev set in~$L$.

If $z$ is a common nearest point from $\gamma $ in~$L$ for $x\in \Om_+$ and $y\in \Om_-$,
then the corresponding support balls
$B_L (x,\|x-z\|)$,
$B_L (y,\|y-z\|)$ touch each other at~$z$ and are separated by the tangent line to the curve~$\gamma $
at the point~$z$;
here, $B_L$~is the ball in the plane~$L$.

Let $\rho_L(x) := \rho_L(x,\gamma)$, where $\rho_L$ is the distance in~$L$.
Let $\cP_L$ be the linear projection onto~$L$ parallel to~$\pi$.
As a~nonhyperplane smooth surface~$\Si $ we consider the inverse image
 $\cP_L^{-1}(\gamma)$.
By construction, the distance $\rho(x,\Si)$ is equal to  $\rho_L(\cP_L (x)) $.
The function $\rho_L(x)$ is infinitely smooth in each of the components $\Om_\pm$,
and hence the function  $\rho(x,\Sigma)$ is infinitely  smooth
on the inverse images  $\cP_L (\Om_\pm)$ of the components~$\Om_\pm$.
We set
$$
u(x) =\begin{cases}
\hphantom{-}\rho(x,\Sigma), & x\in \Om_+, \\
-\rho(x,\Sigma), & x\in \Om_-, \\
\hphantom{-}0, & x\in \Si.
\end{cases}
$$
It is easily checked that  $u(x)$ is a nonaffine  smooth solution of the eikonal equation
$|\nabla f(x)|=1$.

Conversely, assume that $X$ is a~smooth space.
Let $u$ be a~smooth solution of the eikonal equation  and let  $G_c: =u^{-1}(c)$
be an  (arbitrary) level surface of the solution~$u$.
The
level surface of a~smooth solution of the eikonal equation is a~$\delta$-sun (see, e.g., \cite[\S\,3]{Tsa23}).
Vlasov  (see, e.g., \cite[Theorem 3.4]{v73}) showed that, in
a~finite-dimensional space~$X$, each $\delta$-sun is an $\alpha$-sun.
It is well-known that in a~finite-dimensional smooth space~$X$ each
$\alpha$-sun is convex  (see \cite[Definition 5.2 and Theorem 6.1]{ATsBook22}).
So,  $G_c$ is an $\alpha$-sun in~$X$  (see \cite[Definition 5.2]{ATsBook22}).
Hence  $G_c $ is a~hyperplane. As a~result,
the smooth  solutions of the eikonal equation  are precisely the affine functions.
\end{proof}

\section*{Acknowledgment}
The main Theorem 1.1 was obtained with the help of AI.
The authors take responsibility for the content of this paper.

\end{document}